\documentclass[a4paper,11pt]{amsart}

\usepackage[colorlinks,linkcolor=blue,citecolor=blue,bookmarksnumbered,plainpages,driverfallback=dvipdfm,backref=page]{hyperref}
\usepackage{bookmark}
\usepackage{latexsym, amssymb, amsmath, amsthm, mathrsfs, bbm, pstricks, ifthen, amsfonts}
\usepackage{orcidlink}
\usepackage{tikz}
\usepackage{tikz-cd}
\usepackage{hyperref}
\usepackage{enumerate}
\usepackage{version} 

\usepackage[all, knot]{xy}
\xyoption{arc}

\allowdisplaybreaks[4]

\def \Hom{\mathrm{Hom}}
\def \Vec{\mathrm{Vec}}

\def \N{\mathbb{N}}

\def \cc{\mathcal{C}}

\def \dd{\mathcal{D}}
\def \ev{\mathrm{ev}}
\def \coev{\mathrm{coev}}

\def \1{\mathbf{1}}
\def \id{\operatorname{id}}

\def \A{\mathcal{A}}

\def \id{\mathrm{Id}}

\def \im{\mathrm{Im}}
\def \ker{\mathrm{Ker}}

\numberwithin{equation}{section}

\newtheorem{theorem}{Theorem}[section]
\newtheorem{lemma}[theorem]{Lemma}
\newtheorem{proposition}[theorem]{Proposition}

\newtheorem{definition}[theorem]{Definition}
\newtheorem{example}[theorem]{Example}
\newtheorem{remark}[theorem]{Remark}

\excludeversion{invisible}

\begin{document}

\title{Deligne's product of pre-rigid multiring categories}
\thanks{}

\author{Zhenbang Zuo~\orcidlink{0009-0008-9013-0365}}

\address{%
\parbox[b]{\linewidth}{University of Turin, Department of Mathematics ``G. Peano'', via
Carlo Alberto 10, I-10123 Torino, Italy}}
\email{zhenbang.zuo@edu.unito.it }


\begin{abstract}
We show that two non-zero multiring categories are right pre-rigid if and only if their Deligne's tensor product is right pre-rigid. As an application, two non-zero multiring categories have right duals if their Deligne's tensor product has right duals.
\end{abstract}

\date{}
\maketitle

\tableofcontents

\section{Introduction}

The notion of pre-rigid monoidal category is a generalization of rigid monoidal category, which does not require the coevaluation map. A basic example is the category of vector spaces in which there is no coevaluation map for infinite dimensional vector spaces. This notion originates from \cite{GV14}, and it is studied systematically in \cite{AGM23}, although it turns out to be equivalent to the definition of weak dual given in \cite{DP80}.

Deligne's tensor product $\cc \boxtimes \dd$ of two locally finite $\Bbbk$-linear abelian categories $\cc$ and $\dd$ is a $\Bbbk$-linear abelian category equipped with a bifunctor $\boxtimes: \cc \times \dd \to \cc \boxtimes \dd$ which is right exact in both variables, bilinear and has the following universal property: for any $\Bbbk$-linear abelian category $\A$ and any bilinear and right exact in both variables bifunctor $F:\cc \times \dd \to \A$, there exists a unique right exact functor $\bar{F}: \cc \boxtimes \dd \to \A$ satisfying that $\bar{F} \circ \boxtimes = F$. We refer readers to \cite[Definition 1.11.1]{EGNO15} for this definition. Note that Deligne's tensor product dates back to \cite{D90}. 

It is known that if $\cc$ and $\dd$ are two multiring categories admitting right duals, then so is their Deligne's product $\cc \boxtimes \dd$, see \cite[Proposition 4.6.1]{EGNO15}. The proof suggests using the fact that the dualization functors $(-)^*: \cc^{op} \to \cc$ and $(-)^*: \dd^{op} \to \dd$ are right exact, see \cite[Proposition 4.2.9]{EGNO15}. Then, one can use the universal property to obtain the dualization functor in $\cc \boxtimes \dd$. 

However, we cannot use the same proof of \cite[Proposition 4.2.9]{EGNO15} for the pre-rigid case to obtain the right exactness. Indeed, we have a counter-example showing that the pre-dualization functor $(-)^*: \cc^{op} \to \cc$ of a right pre-rigid multiring category $\cc$ may not be right exact, see section \ref{Pre-dualization functor is not always exact}. 

Although we cannot use the same method as in the rigid case, we have an alternative way, which is more straightforward i.e. constructing the pre-duals directly, to show that the Deligne's tensor product of two right pre-rigid multiring categories is right pre-rigid, see Proposition \ref{Main result}. Indeed, the converse of this result is also true, see Proposition \ref{reverse pre-rigid}. As a consequence, we can use this pre-rigid tool to show that if the Deligne's product has right duals, then both component categories have right duals, see Proposition \ref{reverse rigid}.

The paper is organized as follows. In section \ref{Preliminaries}, we recall the definitions of right pre-rigid monoidal category, multiring category and Deligne's product. In section \ref{Pre-dualization functor is not always exact}, we give an example of a right pre-rigid multiring category whose pre-dualization functor is not right exact. In section \ref{Pre-duals}, we show the main result of this paper, i.e. the Deligne's tensor product of two right pre-rigid multiring categories is right pre-rigid (Proposition \ref{Main result}). In section \ref{opposite direction}, we consider the pre-duals from the opposite direction. Together with Proposition \ref{Main result}, we can establish an "if and only if" condition. More precisely, two non-zero multiring categories are right pre-rigid if and only if their Deligne's tensor product is right pre-rigid (Proposition \ref{reverse pre-rigid}). Using this result, we can also establish an "if and only if" condition for the case of admitting right duals (Proposition \ref{reverse rigid}).

\noindent\textit{Notations and conventions}. Throughout this paper, $\Bbbk$ is an algebraically closed field. All categories are assumed to be essentially small, see e.g. \cite[Section 1.1]{EGNO15} for definition of essentially small category. The identity morphism for an object $X$ in a category will be denoted by $\mathrm{Id}_{X}$. For an algebra $A$, we denote the category of finite dimensional left $A$-modules by $A\text{-}\mathrm{mod}$. For a coalgebra $C$, we denote the category of finite dimensional right $C$-comodules by $C\text{-}\mathrm{comod}$. We also denote the category of finite dimensional vector spaces by $\Vec$. For a monoidal category $\cc$, we write $\otimes$ as the tensor product and $1$ as the unit object. Comforted by the MacLane Coherence theorem, we shall consistently be sloppy on associativity and unit constraints.

\section{Preliminaries}\label{Preliminaries}

In this section, we recall some basic definitions and known results.

\begin{definition}\cite{AGM23,GV14}
A monoidal category $(\cc,\otimes,1)$ is called
right pre-rigid if for every object $X$ there exists an object $X^*$ (a pre-dual of $X$) and a
morphism $\ev_{X}:X^* \otimes X\rightarrow 1$ (the evaluation at $X$) with the following universal property: For every morphism $t:T\otimes X\rightarrow 1$ there is a
unique morphism $t^\dag:T\rightarrow X^*$ such that $t=\ev_{X}\circ \left(t^\dag\otimes X\right) .$ Equivalently the map
$$
\Hom_{\cc} \left( T,X^* \right) \rightarrow \Hom_{\cc}\left( T\otimes X,1 \right) :u\mapsto \ev_{X}\circ \left( u\otimes X\right)
$$
is bijective for every object $T$ in $\cc$.

Similarly, one could define a monoidal category $(\cc,\otimes,1)$ to be
left pre-rigid if for every object $X$ there exists an object ${}^* X$ and a
morphism $\ev'_{X}:X \otimes {}^* X\rightarrow 1$ such
that the map
\begin{equation*}
\Hom_{\cc}\left( T,{}^*X\right) \rightarrow \Hom_{\cc}\left( X\otimes T,1 \right) :u\mapsto \ev'_{X}\circ \left( X\otimes u\right)
\end{equation*}
is bijective for every object $T$ in $\cc$.
\end{definition}

Be careful, about (pre-)dual, the "left" and "right" in \cite{AGM23} and \cite{EGNO15} are exactly the opposite of each other. In our paper, we follow the convention of \cite{AGM23}. We recall that this definition induces the pre-dualization functor $(-)^*:\cc^{op} \to \cc$.

\begin{lemma}\cite[Lemma 2.20]{AGM23}
Let $\cc$ be a right pre-rigid monoidal category. The assignment $X \mapsto X^*$ induces a functor $(-)^*:\cc^{op} \to \cc$ such that 
$$
\Hom_{\cc} \left( T,X^* \right) \rightarrow \Hom_{\cc}\left( T\otimes X,1 \right) :u\mapsto \ev_{X}\circ \left( u\otimes X\right)
$$
is natural in $T$ and $X$.
\end{lemma}

More precisely, for any morphism $f:X \to Y$, the pre-dual $f^*:Y^* \to X^*$ of $f$ is defined by $f^*:=(\ev_Y(Y^*\otimes f))^{\dagger}$. 

Under the convention that an abelian monoidal category is a monoidal category which is abelian with additive tensor product, we recall the definition of multiring category and Deligne's tensor product as follows.

\begin{definition}\cite[Definition 4.2.3]{EGNO15} 
A multiring category $\cc$ over $\Bbbk$ is a locally finite $\Bbbk$-linear abelian monoidal category with bilinear and biexact tensor product. If in addition $\mathrm{End}_{\cc}(1) = \Bbbk$, we will call $\cc$ a ring category.
\end{definition}

\begin{definition}\cite[Definition 1.11.1]{EGNO15} 
Let $\cc$, $\dd$ be two locally finite $\Bbbk$-linear abelian categories. Deligne's tensor product $\cc \boxtimes \dd$ is a $\Bbbk$-linear abelian category equipped with a bifunctor
$$
\boxtimes: \cc \times \dd \to \cc \boxtimes \dd: (X,Y) \mapsto X \boxtimes Y 
$$
which is right exact in both variables, bilinear and has the following universal property: for any $\Bbbk$-linear abelian category $\A$ and any bilinear and right exact in both variables bifunctor $F:\cc \times \dd \to \A$, there exists a unique right exact functor $\bar{F}: \cc \boxtimes \dd \to \A$ satisfying that $\bar{F} \circ \boxtimes = F$. 
\end{definition}

Deligne's tensor product possesses the following good properties.

\begin{proposition}\cite[Proposition 1.11.2]{EGNO15}\label{Proposition 1.11.2}
\begin{enumerate}
    \item Let $C$, $D$ be coalgebras and let $\cc=C\text{-}\mathrm{comod}$ and $\dd=D\text{-}\mathrm{comod}$. Then, $\cc \boxtimes \dd = (C\otimes D)\text{-}\mathrm{comod}$.
    \item Let $\cc$, $\dd$ be two locally finite $\Bbbk$-linear abelian categories. Then, the bifunctor $\boxtimes$ is exact in both variables and satisfies
    $$
    \Hom_{\cc}(X_1,Y_1) \otimes \Hom_{\dd}(X_2,Y_2) \cong \Hom_{\cc \boxtimes \dd}(X_1 \boxtimes X_2, Y_1 \boxtimes Y_2).
    $$
\end{enumerate}
\end{proposition}

\begin{proposition}\cite[Proposition 4.6.1]{EGNO15}\label{Deligne multiring}
Let $\cc$, $\dd$ be two multiring categories. Deligne's tensor product $\cc \boxtimes \dd$ is a multiring category. More precisely, the tensor product of $\cc \boxtimes \dd$ is given by 
$$
X \otimes Y:= ((T_{\cc} \boxtimes T_{\dd})\circ (23))(X \boxtimes Y)
$$
for $X$, $Y$ in $\cc \boxtimes \dd$, where $T_{\cc}:\cc \boxtimes \cc \to \cc$, $T_{\dd}:\dd \boxtimes \dd \to \dd$ are the exact functors induced by the tensor products and $(23)$ is the permutation of components $2$ and $3$. This means that for $X_1$, $Y_1 \in \cc$ and $X_2$, $Y_2 \in \dd$, 
$$
(X_1 \boxtimes X_2) \otimes (Y_1 \boxtimes Y_2):= (X_1\otimes Y_1) \boxtimes (X_2 \otimes Y_2).
$$
Besides, if $\cc$ and $\dd$ are rigid, then so is $\cc \boxtimes \dd$.
\end{proposition}

In the end of this section, we give an example which is a multiring category but not pre-rigid. This implies that the main result of this paper is not trivial.

\begin{example}
Consider the monoid $M$ generated by $b$ and $a_i$ for $i \geq 1$ satisfies that $a_ib = 1_M$ for all $i \geq 1$, i.e. 
$$
M= \langle b, a_1, a_2, \cdots | a_ib = 1_M \text{ for all } i\geq 1 \rangle.
$$
Let $\Vec_M$ be the category of finite dimensional $M$-graded $\Bbbk$-vector spaces. By \cite[Example 4.2.4]{EGNO15}, $\Vec_M$ is a multiring category. Let $V$ be the object in $\Vec_M$ such that $V_b:=\Bbbk$ and $V_g:= 0 $ for $g \not= b$. Suppose $V$ has a right pre-dual $V^*$. For every $i \geq 1$, let $T_i$ be the object in $\Vec_M$ such that $(T_i)_{a_i}:= \Bbbk$ and $(T_i)_g :=0$ for $g \not= a_i$. Since $a_i b = 1_M$, we have $(T_i \otimes V)_{1_M} = \Bbbk$ and $(T_i \otimes V)_g = 0$ for $g\not= 1_M$. Thus,
$$
\Hom_{\Vec_M}(T_i \otimes V,1) = \Hom_{\Vec}(\Bbbk,\Bbbk) \cong \Bbbk. 
$$
Since any $f:T_i \to V^*$ in $\Vec_M$ is non-zero only in degree $a_i$, we can obtain that $\Hom_{\Vec_M}(T_i,V^*) \cong (V^*)_{a_i}$. In fact, the isomorphism is given by $f \mapsto f(1)$ with inverse $v \mapsto (1 \mapsto v)$. Since $V^*$ is a right pre-dual of $V$, we have 
$$
(V^*)_{a_i} \cong \Hom_{\Vec_M}(T_i,V^*) \cong \Hom_{\Vec_M}(T_i\otimes V,1)\cong \Bbbk
$$ 
for every $i \geq 1$. This means that $V^*$ is infinite dimensional. Hence, a contradiction. It follows that $\Vec_M$ is not right pre-rigid. 
\end{example}

Besides, we remind readers that $\Vec_M$ is right rigid if and only if $M$ is a group, see \cite[Example 2.10.14]{EGNO15}.

\section{Pre-dualization functor is not always exact}\label{Pre-dualization functor is not always exact}

In this section, we present an example of a right pre-rigid multiring category whose pre-dualization functor is not right exact.

Let $M = \{ 1, a, b \}$ be the monoid with identity $1$ satisfying that 
$$
a^2=a,\ b^2=b,\ ab=b,\ ba=a.
$$
Let $H=\Bbbk M$ be the monoid algebra with coalgebra structure
$$
\Delta(m)=m\otimes m,\ \varepsilon(m)=1
$$
for any $m$ in $M$. Let $\cc := H\text{-}\mathrm{mod}$ be the category of finite dimensional left $H$-modules. It is clear that $H$ is a finite dimensional bialgebra. Hence, by \cite[Theorem 5.2.3]{EGNO15}, $\cc$ is a ring category with monoidal structure $\otimes = \otimes_{\Bbbk}$ and $1 = \Bbbk$.

\begin{proposition}\label{right pre-rigid monoidal category}
$\cc$ is a right pre-rigid monoidal category.
\end{proposition}

\begin{proof}
Let $X$ be an object in $\cc$. Denote the left actions of $a$ and $b$ on $X$ by $A_X:X\to X$ and $B_X:X \to X$, respectively. More precisely, $A_X(x):=ax$ and $B_X(x):=bx$ for any $x$ in $X$. Denote by $N_X:=\ker (A_X)+ \ker (B_X)$, and the canonical projection by $\pi_X:X \to X/N_X$. For any $X$ in $\cc$, define 
$$
X^*:= \Hom_{\Bbbk}(X/N_X,\Bbbk)
$$
with trivial left $H$-action, and define
$$
\ev_X:X^* \otimes X \to \Bbbk, \quad \ev_X(\lambda\otimes x):= \lambda (\pi_X(x))
$$
for any $\lambda$ in $X^*$ and $x$ in $X$. First, we show that $\ev_X$ is in $\cc$, i.e. it is left $H$-linear. Since $a^2=a$, and $b^2=b$, we have 
$$
A_X(ax-x)= a^2x-ax = 0, \ \text{ and } \ B_X(bx-x)= b^2x-bx = 0.
$$
This means that $ax-x$ is in $\ker (A_X) \subset N_X$ and $bx-x$ is in $\ker (B_X) \subset N_X$. Besides, $1x-x =0$ is in $N_X$. We obtain that $mx-x$ is in $N_X$ for any $m$ in $M$. Consequently, $\pi_X(mx)=\pi_X(x)$. Therefore,
$$
\begin{aligned}
\ev_X(m\cdot (\lambda \otimes x)) &= \ev_X((m\cdot \lambda) \otimes m x) = \ev_X( \lambda \otimes mx)\\
&= \lambda (\pi_X(mx)) = \lambda (\pi_X(x)) = \ev_X( \lambda \otimes x) = m\cdot \ev_X( \lambda \otimes x).
\end{aligned}
$$
It follows that $\ev_X$ is left $H$-linear. Now, we show that $X^*$ is a pre-dual of $X$. We first show that for any $T$ in $\cc$ 
$$
\Hom_{\cc}(T,X^*) \cong \Hom_{\Bbbk}(T/N_T, X^*).
$$
For a left $H$-linear map $u:T \to X^*$ and any $m \in M$, $t\in T$, we have 
$$
u(mt) = m\cdot u(t)= u(t).
$$
By taking $m=a$ and $b$, this equation means that $u(t) =0$ for any $t$ in $\ker (A_T)$ and $\ker (B_T)$, and hence $N_T$. By the universal property of $\pi_T:T \to T/N_T$, there is a unique $\Bbbk$-linear map $\bar{u}:T/N_T \to X^*$ such that $u=\bar{u} \pi_T$. Conversely, for any $v \in \Hom_{\Bbbk}(T/N_T, X^*)$, $m\in M$, $t\in T$, we have 
$$
v \pi_T(mt) = v \pi_T(t) = m \cdot (v \pi_T)(t),
$$
which implies that $v \pi_T$ is left $H$-linear. Thus, 
$$
\Phi:\Hom_{\cc}(T,X^*) \to \Hom_{\Bbbk}(T/N_T, X^*), \quad \Phi(u):=\bar{u}
$$
is an isomorphism with inverse
$$
\Psi:\Hom_{\Bbbk}(T/N_T, X^*) \to \Hom_{\cc}(T,X^*), \quad \psi(v):=v \pi_T.
$$
It is clear that 
$$
\Hom_{\Bbbk}(T/N_T, X^*) = \Hom_{\Bbbk}(T/N_T, \Hom_{\Bbbk}(X/N_X,\Bbbk)) \cong \Hom_{\Bbbk}(T/N_T \otimes X/N_X, \Bbbk).
$$
It remains to show that 
$$
\Hom_{\Bbbk}(T/N_T \otimes X/N_X, \Bbbk) \cong \Hom_{\cc}(T \otimes X,\Bbbk).
$$
For any $m \in M$ and $x \in X$, since $mx-x$ is in $N_X$, we have 
$$
m\cdot (x+N_X) = mx + N_X = x+ N_X.
$$
This implies that the left $H$-action of $X/N_X$ is trivial. For any $h$ in $H$, we write $h = \sum_{m\in M} c_m m$ where $c_m \in \Bbbk$. Then, for any $x \in X$, we have 
$$
\pi_X(hx) = \sum_{m\in M} c_m \pi_X(mx) = \sum_{m\in M} c_m \pi_X(x) = \varepsilon(h) \pi_X(x) = h \cdot \pi_X(x).
$$
Therefore, $\pi_X$ is left $H$-linear. Similarly, $\pi_T$ is left $H$-linear. As a consequence, $\pi_T \otimes \pi_X$ is left $H$-linear. Furthermore, one can obtain that the left $H$-action of $T/N_T \otimes X/N_X$ is trivial. Thus, for any $f \in \Hom_{\Bbbk}(T/N_T \otimes X/N_X, \Bbbk)$, $h \in H$, $z \in T/N_T \otimes X/N_X$, we have
$$
f(h\cdot z) = f(\varepsilon(h)z) = \varepsilon(h) f(z) = h \cdot f(z).
$$
Hence, $f$ is left $H$-linear, so is $f (\pi_T\otimes \pi_X)$. Define
$$
\Phi': \Hom_{\Bbbk}(T/N_T \otimes X/N_X, \Bbbk) \to \Hom_{\cc}(T \otimes X,\Bbbk), \quad \Phi'(f):= f (\pi_T\otimes \pi_X)
$$
where $f$ is in $\Hom_{\Bbbk}(T/N_T \otimes X/N_X, \Bbbk)$. For any $g \in \Hom_{\cc}(T \otimes X,\Bbbk)$, if $x$ is in $\ker(A_X)$, then 
$$
g(t \otimes x) = a \cdot g(t \otimes x) = g(at \otimes ax) = 0.
$$
If $x$ is in $\ker(B_X)$, then
$$
g(t \otimes x) = b \cdot g(t \otimes x) = g(bt \otimes bx) = 0.
$$
It follows that $g$ vanishes on $T \otimes N_X$. Similarly, $g$ also vanishes on $N_T \otimes X$. Since $T\otimes N_X+N_T\otimes X = \ker(\pi_T \otimes \pi_X)$, we can define
$$
\Psi':\Hom_{\cc}(T \otimes X,\Bbbk) \to \Hom_{\Bbbk}(T/N_T \otimes X/N_X, \Bbbk)
$$
by
$$
\Psi'(g)((t+N_T) \otimes (x+N_X)):= g(t\otimes x)
$$
where $g \in \Hom_{\cc}(T \otimes X,\Bbbk)$. Then, for any $t\in T$, $x \in X$, we have 
$$
\Phi'\Psi'(g)(t\otimes x)= \Psi'(g) (\pi_T\otimes \pi_X)(t\otimes x) = \Psi'(g)((t+N_T) \otimes (x+N_X)) = g(t\otimes x),
$$
where $g \in \Hom_{\cc}(T \otimes X,\Bbbk)$. Besides, 
$$
\begin{aligned}
\Psi' \Phi'(f)((t+N_T) \otimes (x+N_X))&= \Phi'(f)(t \otimes x) = f (\pi_T\otimes \pi_X)(t \otimes x)\\ 
&= f((t+N_T) \otimes (x+N_X)),
\end{aligned}
$$
where $f \in \Hom_{\Bbbk}(T/N_T \otimes X/N_X, \Bbbk)$. Hence, $\Phi'$ is an isomorphism with inverse $\Psi'$, and we obtain a sequence of isomorphisms
$$
\begin{aligned}
\Hom_{\cc}(T,X^*) &\overset{\Phi}{\cong} \Hom_{\Bbbk}(T/N_T, X^*) = \Hom_{\Bbbk}(T/N_T, \Hom_{\Bbbk}(X/N_X,\Bbbk))\\
&\overset{\Phi''}{\cong} \Hom_{\Bbbk}(T/N_T \otimes X/N_X, \Bbbk) \overset{\Phi'}{\cong} \Hom_{\cc}(T \otimes X,\Bbbk).
\end{aligned}
$$
Indeed, this sequence of isomorphisms sends $u \in \Hom_{\cc}(T,X^*)$ to $\ev_X(u\otimes \id_X)$. More precisely, the adjunction isomorphism $\Phi''$ implies that
$$
\begin{aligned}
\Phi'' \Phi(u) ((t+N_T) \otimes (x+N_X)) &= ( \Phi(u)(t+N_T) )(x+N_X)\\
&= ( \Phi(u)\pi_T(t) )(x+N_X) = u(t)(x+N_X).
\end{aligned}
$$
Thus,
$$
\begin{aligned}
\Phi' \Phi'' \Phi(u)(t\otimes x) &= \Phi'' \Phi(u) (\pi_T\otimes \pi_X)(t\otimes x)\\
&= \Phi'' \Phi(u)((t+N_T) \otimes (x+N_X))\\
&= u(t)(x+N_X) = u(t)(\pi_X(x)) = \ev_X(u(t)\otimes x).
\end{aligned}
$$
Hence, $\Phi' \Phi'' \Phi(u) = \ev_X(u\otimes \id_X)$. This means that $\cc$ is right pre-rigid.
\end{proof}

\begin{remark}\label{rmk: finite multiring category}
Indeed, any finite multiring category $\cc$ is right pre-rigid. Note that $\Hom_{\cc}(-\otimes X,1):\cc^{op} \to \Vec$ is a $\Bbbk$-linear left exact functor. Since $\cc$ is finite abelian, so is $\cc^{op}$. By \cite[Corollary 1.8.11]{EGNO15}, there is an object $V$ in $\cc$ such that $\Hom_{\cc}(-\otimes X,1) \cong \Hom_{\cc^{op}}(V,-)$. Hence, for any object $T$ in $\cc$, we have
$$
\Hom_{\cc}(T\otimes X,1) \cong \Hom_{\cc^{op}}(V,T) = \Hom_{\cc}(T,V).
$$
\end{remark}

\begin{proposition}
The pre-dualization functor of $\cc$ is not right exact.
\end{proposition}

\begin{proof}
Let $V = \Bbbk e_1 \oplus \Bbbk e_2$ with basis $e_1= \binom{1}{0}$ and $e_2=\binom{0}{1}$. It is routine to check that $V$ is a left $H$-module with module structure
$$
A_V:=\begin{pmatrix}
1 & 0 \\ 0 & 0 
\end{pmatrix}, \quad 
B_V:=\begin{pmatrix}
1 & 1 \\ 0 & 0 
\end{pmatrix},
$$
since
$$
A_V^2=A_V,\ B_V^2=B_V,\ A_VB_V=B_V,\ B_VA_V=A_V.
$$ 
More specifically, 
$$
\begin{aligned}
&a\cdot e_1:= A_V(e_1) = e_1, \quad a\cdot e_2:= A_V(e_2) = 0,\\
&b\cdot e_1:= B_V(e_1) = e_1, \quad b\cdot e_2:= B_V(e_2) = e_1.  
\end{aligned}
$$
Clearly, $\Bbbk e_1$ is a left $H$-module with trivial module structure. Therefore, we have a short exact sequence 
$$
\begin{tikzcd}
0 \ar[r] & \Bbbk e_1 \ar[r,"i"] & V \ar[r,"p"] & \Bbbk e_2 \ar[r] & 0
\end{tikzcd}
$$
in $\cc$, where $i$ is the canonical inclusion, $p$ is the canonical projection, and the left $H$-action on $\Bbbk e_2$ is induced by the quotient, i.e. $a\cdot e_2 = b \cdot e_2 =0$. Note that $A_{\Bbbk e_2} = B_{\Bbbk e_2} = 0$ means that $\ker(A_{\Bbbk e_2}) = \ker(B_{\Bbbk e_2}) = \Bbbk e_2$. Hence, $N_{\Bbbk e_2} = \Bbbk e_2$. Consequently, $(\Bbbk e_2)^* = 0$. Besides, since $\ker(A_V)= \Bbbk e_2$ and $\ker(B_V)=\Bbbk (e_1-e_2)$, we have $N_V=V$. It follows that $V^*=0$. Moreover, since $A_{\Bbbk e_1} = B_{\Bbbk e_1} = \id_{e_1}$, we have $\ker(A_{\Bbbk e_1}) = \ker(B_{\Bbbk e_1}) = 0$ and hence $N_{\Bbbk e_1} = 0$. This indicates that $(\Bbbk e_1)^* = \Bbbk e_1$. Suppose that the pre-dualization functor $(-)^*:\cc^{op} \to \cc$ is right exact. Then, we have a short exact sequence
$$
\begin{tikzcd}
(\Bbbk e_2)^* \ar[r,"p^*"] & V^* \ar[r,"i^*"] & (\Bbbk e_1)^* \ar[r] & 0.
\end{tikzcd}
$$
As we computed above, this short exact sequence is 
$$
\begin{tikzcd}
0 \ar[r,"p^*"] & 0 \ar[r,"i^*"] & \Bbbk e_1 \ar[r] & 0.
\end{tikzcd}
$$
However, this sequence is not exact. Hence, we have a contradiction, so the pre-dualization functor of $\cc$ is not right exact.
\end{proof}

\section{Pre-duals in Deligne's product}\label{Pre-duals}

In this section, we are going to show that the Deligne's tensor product of two right pre-rigid multiring categories is still right pre-rigid (Proposition \ref{Main result}). The main strategy is using \cite[Theorem 1.9.15]{EGNO15}, which states that any essentially small locally finite abelian category over $\Bbbk$ is equivalent to the category of finite dimensional right comodules of a certain coalgebra, to show the existence of certain exact sequence in the Deligne's product (Lemma \ref{exact sequence}).

Let $C$, $D$ be coalgebras over $\Bbbk$, and $i_{C_0}:C_0 \to C$, $i_{D_0}:D_0 \to D$ be their subcoalgebras, respectively. Then, there is a corestriction of coscalars functor 
$$
\Phi: (C_0 \otimes D_0)\text{-}\mathrm{comod} \to (C \otimes D)\text{-}\mathrm{comod}
$$
which maps $(M,\rho_0)$ to $(M,(M \otimes i_{C_0} \otimes i_{D_0})\rho_0)$, see e.g. \cite[11.9]{BW03}.

\begin{lemma}\label{corestriction of coscalars exact}
The corestriction of coscalars functor 
$$
\Phi: (C_0 \otimes D_0)\text{-}\mathrm{comod} \to (C \otimes D)\text{-}\mathrm{comod}
$$ 
is exact.
\end{lemma}

\begin{proof}
Since images, kernels and cokernels in a comodule category are computed on the underlying vector spaces, a short exact sequence in $(C_0 \otimes D_0)\text{-}\mathrm{comod}$ is a short exact sequence in $\Vec$, and hence a short exact sequence in $(C \otimes D)\text{-}\mathrm{comod}$. Thus, $\Phi$ is exact.
\end{proof}

\begin{lemma}\label{exact sequence}
Let $\cc$, $\dd$ be locally finite $\Bbbk$-linear abelian categories. Then, for any object $T$ of $\cc \boxtimes \dd$, there is an exact sequence
$$
\begin{tikzcd}
(X_0\boxtimes Y_0)^m \ar[r] & (X_0\boxtimes Y_0)^n \ar[r] & T \ar[r] & 0
\end{tikzcd}
$$
in $\cc \boxtimes \dd$ where $X_0$ in $\cc$ and $Y_0$ in $\dd$ for some positive integers $m$ and $n$.
\end{lemma}

\begin{proof}
By \cite[Theorem 1.9.15]{EGNO15}, there are coalgebras $C$ and $D$ over $\Bbbk$ such that 
$$
\cc \simeq C\text{-}\mathrm{comod}, \text{ and } \dd \simeq D\text{-}\mathrm{comod}.
$$
By Proposition \ref{Proposition 1.11.2}, $\cc \boxtimes \dd \simeq (C\otimes D)\text{-}\mathrm{comod}$. For any $T$ in $\cc \boxtimes \dd$, consider the corresponding finite dimensional right $C \otimes D$-comodule $X$ with coaction $\rho:X \to X \otimes C \otimes D$. Denote the $\Bbbk$-basis of $X$ by $\{x_1,\cdots,x_n \}$. For $i = 1, \cdots, n$, we write 
$$
\rho(x_i) = \sum_{j=1}^n \sum_{s} x_j\otimes  c^i_{js} \otimes d^i_{js}
$$
where $c^i_{js}$ is in $C$ and $d^i_{js}$ is in $D$ for any $j$ and $s$. By the fundamental theorem of coalgebras, see e.g. \cite[5.1.1]{M93}, there are finite dimensional subcoalgebras $C_0 \subset C$, $D_0 \subset D$ containing all $c^i_{js}$ and $d^i_{js}$, respectively. This means that $X$ is a finite dimensional right $C_0 \otimes D_0$-comodule. By Proposition \ref{Proposition 1.11.2} again, we have $C_0\text{-}\mathrm{comod} \boxtimes D_0\text{-}\mathrm{comod} \simeq (C_0 \otimes D_0)\text{-}\mathrm{comod}$.

Since $(C_0 \otimes D_0)^*$ is a finite dimensional algebra, it is a generator of $(C_0 \otimes D_0)^*\text{-}\mathrm{mod}$. Since $(C_0 \otimes D_0)\text{-}\mathrm{comod} \simeq (C_0 \otimes D_0)^*\text{-}\mathrm{mod}$, we obtain that $R:= C_0^* \otimes D_0^* \cong (C_0 \otimes D_0)^*$ is a generator of $(C_0 \otimes D_0)\text{-}\mathrm{comod}$. Therefore, we have an epimorphism $p:R^n \to X$. Because $\ker(p)$ is also in $(C_0 \otimes D_0)\text{-}\mathrm{comod}$, we have an epimorphism $q:R^m \to \ker(p)$. Denote the composite of $q$ with the canonical inclusion $\ker(p) \hookrightarrow R^n$ by $t:R^m \to R^n$. Then, $\im(t) = \im(q) = \ker(p)$. This means that
$$
\begin{tikzcd}
R^m \ar[r,"t"] & R^n \ar[r,"p"] & X \ar[r] & 0
\end{tikzcd}
$$
is exact in $(C_0 \otimes D_0)\text{-}\mathrm{comod}$. By Lemma \ref{corestriction of coscalars exact}, we get that the above sequence is also exact in $(C \otimes D)\text{-}\mathrm{comod}$. By the equivalence $\cc \boxtimes \dd \simeq (C\otimes D)\text{-}\mathrm{comod}$, $R = C_0^* \otimes D_0^*$ corresponds to $X_0\boxtimes Y_0$ where $X_0$, $Y_0$ are the counterparts of $C_0^*$ and $D_0^*$ in $\cc \simeq C\text{-}\mathrm{comod}$ and $\dd \simeq D\text{-}\mathrm{comod}$, respectively. Hence, we obtain the following exact sequence
$$
\begin{tikzcd}
(X_0\boxtimes Y_0)^m \ar[r] & (X_0\boxtimes Y_0)^n \ar[r] & T \ar[r] & 0
\end{tikzcd}
$$
in $\cc \boxtimes \dd$.
\end{proof}

\begin{remark}\label{opposite exact sequence}
Recall that $(\cc \boxtimes \dd)^{op} \simeq \cc^{op} \boxtimes \dd^{op}$, see e.g. \cite[Proposition 11.10 (c)]{Milne26}. By applying Lemma \ref{exact sequence} to this equivalence, we obtain that for any object $T$ of $\cc \boxtimes \dd$ there is an exact sequence
$$
\begin{tikzcd}
0 \ar[r] &  T\ar[r] & (X'\boxtimes Y')^n \ar[r] & (X'\boxtimes Y')^m
\end{tikzcd}
$$
in $\cc \boxtimes \dd$ where $X'$ in $\cc$ and $Y'$ in $\dd$.
\end{remark}

\begin{lemma}\label{isomorphism}
Let $\cc$, $\dd$ be locally finite $\Bbbk$-linear abelian categories. Consider $\Bbbk$-linear left exact functors $F$, $F': (\cc \boxtimes \dd)^{op}\to \Vec$ and a natural transformation $\eta:F \to F'$. Suppose $\eta_{X\boxtimes Y}:F(X\boxtimes Y) \to F'(X\boxtimes Y)$ is an isomorphism for all $X$ in $\cc$ and $Y$ in $\dd$. Then, $\eta_T$ is an isomorphism for any $T$ in $\cc \boxtimes \dd$.
\end{lemma}

\begin{proof}
By Lemma \ref{exact sequence}, there is an exact sequence
$$
\begin{tikzcd}
(X_0\boxtimes Y_0)^m \ar[r,"f"] & (X_0\boxtimes Y_0)^n \ar[r] & T \ar[r] & 0
\end{tikzcd}
$$
in $\cc \boxtimes \dd$. Denote the image factorization of $f:(X_0\boxtimes Y_0)^m \to (X_0\boxtimes Y_0)^n$ by $f =iq$ where $i:\im(f) \to (X_0\boxtimes Y_0)^n$ and $q:(X_0\boxtimes Y_0)^m \to \im(f)$. Then, we have a short exact sequence
$$
\begin{tikzcd}
0 \ar[r] & \im(f) \ar[r,"i"] & (X_0\boxtimes Y_0)^n \ar[r] & T \ar[r] &0. 
\end{tikzcd}
$$
Since $F$ and $F'$ are left exact, we get exact sequences
$$
\begin{tikzcd}
0 \ar[r] & F(T) \ar[r] & F((X_0\boxtimes Y_0)^n) \ar[r,"F(i)"] & F(\im(f)), 
\end{tikzcd}
$$
and
$$
\begin{tikzcd}
0 \ar[r] & F'(T) \ar[r] & F'((X_0\boxtimes Y_0)^n) \ar[r,"F'(i)"] & F'(\im(f)). 
\end{tikzcd}
$$
Besides, since $(X_0\boxtimes Y_0)^m \overset{q}{\to} \im(f) \to 0$ is exact, we have that $F(q)$ and $F'(q)$ are monomorphisms. Thus, $\ker(F(f)) = \ker(F(q)F(i)) = \ker(F(i))$ and similarly $\ker(F'(f)) = \ker(F'(i))$. Therefore, the two rows of the following commutative diagram are exact
$$
\begin{tikzcd}
0 \ar[r] \ar[d] & 0 \ar[r] \ar[d] & F(T) \ar[r] \ar[d,"\eta_T"] & F((X_0\boxtimes Y_0)^n) \ar[r,"F(f)"] \ar[d,"\eta_{(X_0\boxtimes Y_0)^n}"] & F((X_0\boxtimes Y_0)^m) \ar[d,"\eta_{(X_0\boxtimes Y_0)^m}"]\\
0 \ar[r] & 0 \ar[r] & F'(T) \ar[r] & F'((X_0\boxtimes Y_0)^n) \ar[r,"F'(f)"] & F'((X_0\boxtimes Y_0)^m). 
\end{tikzcd}
$$
Since $F$ and $F'$ are additive functors, we have canonical isomorphisms 
$$
a:F((X_0\boxtimes Y_0)^n) \to (F(X_0\boxtimes Y_0))^n \ \text{ and } \ a':F'((X_0\boxtimes Y_0)^n) \to (F'(X_0\boxtimes Y_0))^n
$$ 
which are given by 
$$
a(x)=(F(\iota_1)(x), \cdots, F(\iota_n)(x)) \ \text{ and } \  a'(x)=(F'(\iota_1)(x), \cdots, F'(\iota_n)(x))
$$ 
where $\iota_i: X_0\boxtimes Y_0 \to (X_0\boxtimes Y_0)^n$ are canonical inclusions. Since $F'(\iota_i) \eta_{(X_0\boxtimes Y_0)^n} = \eta_{X_0\boxtimes Y_0} F(\iota_i)$, one can easily check that $a' \eta_{(X_0\boxtimes Y_0)^n} = (\eta_{X_0\boxtimes Y_0})^n a$. Consequently, we have $\eta_{(X_0\boxtimes Y_0)^n}$ is an isomorphism. Similarly, $\eta_{(X_0\boxtimes Y_0)^m}$ is an isomorphism. By Five Lemma, $\eta_T$ is an isomorphism.
\end{proof}

In order to give a pre-dual for all objects in the Deligne's product, we first consider pre-duals at objects of the form $X \boxtimes Y$.

\begin{lemma}\label{pre-dual of X Y}
Let $\cc$, $\dd$ be right pre-rigid multiring categories. For any $X$ in $\cc$ and $Y$ in $\dd$, the object $X^* \boxtimes Y^*$ is a pre-dual of $X \boxtimes Y$ in $\cc \boxtimes \dd$. More specifically, an evaluation at $X \boxtimes Y$ is given by 
$$
\ev_{X \boxtimes Y}:= \ev_X \boxtimes \ev_Y: (X^* \boxtimes Y^*) \otimes (X \boxtimes Y) \to 1_{\cc} \boxtimes 1_{\dd} = 1_{\cc \boxtimes \dd}.
$$
\end{lemma}

\begin{proof}
For $S$ in $\cc \boxtimes \dd$, define 
$$
\eta_S: \Hom_{\cc \boxtimes \dd}(S,X^* \boxtimes Y^*) \rightarrow \Hom_{\cc \boxtimes \dd}( S\otimes (X \boxtimes Y), 1 ) \ \text{ by } \ \eta_S(u):= \ev_{X\boxtimes Y}\circ ( u\otimes \id_{X\boxtimes Y}).
$$
For any $u$ in $\Hom_{\cc \boxtimes \dd}(S,X^* \boxtimes Y^*)$ and $f:S' \to S$ in $\cc \boxtimes \dd$, we have 
$$
\begin{aligned}
\eta_{S'}(uf) &= \ev_{X\boxtimes Y}\circ ( uf \otimes \id_{X\boxtimes Y}) = \ev_{X\boxtimes Y}\circ ( u \otimes \id_{X\boxtimes Y}) (f \otimes \id_{X\boxtimes Y})\\
&= \eta_{S}(u)(f \otimes \id_{X\boxtimes Y}).
\end{aligned}
$$
This means that there is a natural transformation 
$$
\eta: \Hom_{\cc \boxtimes \dd}(-,X^* \boxtimes Y^*) \to \Hom_{\cc \boxtimes \dd}( - \otimes (X \boxtimes Y), 1 ).
$$
We would like to show that $\eta_T$ is an isomorphism for any $T$ in $\cc \boxtimes \dd$. By Lemma \ref{isomorphism}, it suffices to show $\eta_{A\boxtimes B}$ is an isomorphism for all $A$ in $\cc$ and $B$ in $\dd$. By Proposition \ref{Proposition 1.11.2}, we have isomorphisms
$$
\Phi_1:\Hom_{\cc}(A,X^*) \otimes \Hom_{\dd}(B,Y^*) \to \Hom_{\cc \boxtimes \dd}(A \boxtimes B, X^* \boxtimes Y^*)
$$
and
$$
\Phi_2:\Hom_{\cc}(A \otimes X, 1_{\cc}) \otimes \Hom_{\dd}(B \otimes Y, 1_{\dd} ) \to \Hom_{\cc \boxtimes \dd}((A \otimes X) \boxtimes (B \otimes Y), 1_{\cc} \boxtimes 1_{\dd}).
$$
Besides, since $\cc$ and $\dd$ are right pre-rigid, there is a canonical isomorphism
$$
\Phi_3:\Hom_{\cc}(A,X^*) \otimes \Hom_{\dd}(B,Y^*) \to \Hom_{\cc}(A \otimes X, 1_{\cc}) \otimes \Hom_{\dd}(B \otimes Y,1_{\dd} ).
$$
Therefore, for any $f$ in $\Hom_{\cc}(A,X^*)$ and $g$ in $\Hom_{\dd}(B,Y^*)$, we have  
$$
\begin{aligned}
\Phi_2 \Phi_3(f \otimes g) &= \Phi_2 ((\ev_{X}\circ (f\otimes X)) \otimes (\ev_{Y}\circ (g\otimes Y)))\\
&= (\ev_{X}\circ (f\otimes X)) \boxtimes (\ev_{Y}\circ (g\otimes Y))\\
&= (\ev_{X}\boxtimes \ev_{Y}) \circ ((f\otimes X) \boxtimes (g\otimes Y))\\
&= \ev_{X \boxtimes Y}((f \boxtimes g) \otimes (X\boxtimes Y))\\
&= \eta_{A \boxtimes B}(f\boxtimes g) = \eta_{A \boxtimes B} \Phi_1(f \otimes g).
\end{aligned}
$$
This implies that $\Phi_2 \Phi_3 = \eta_{A \boxtimes B} \Phi_1$, and hence $\eta_{A \boxtimes B} = \Phi_2 \Phi_3 \Phi_1^{-1}$ is an isomorphism. As a result, $X^* \boxtimes Y^*$ is a pre-dual of $X \boxtimes Y$. 
\end{proof}

The following lemma will be used repeatedly. 

\begin{lemma}\label{representable functor}
Let $\cc$ be a locally finite $\Bbbk$-linear abelian category. Consider an exact sequence 
$$
\begin{tikzcd}
0 \ar[r] & K \ar[r,"\iota"] & F \ar[r,"\alpha"] & G
\end{tikzcd}
$$
in the category of $\Bbbk$-linear functors from $\cc^{op}$ to $\Vec$, where $0$ is the zero functor, $\iota$ and $\alpha$ are natural transformations, and exactness is objectwise. If $F$ and $G$ are representable, then so is $K$. 
\end{lemma}

\begin{proof}
Since $F$ and $G$ are representable, there are natural isomorphisms
$$
\beta:\Hom_{\cc}(-,X) \to F \ \text{ and } \ \gamma:\Hom_{\cc}(-,Y) \to G
$$
where $X$, $Y$ are objects in $\cc$. As in the Yoneda lemma, there is a morphism $\varphi:X \to Y$ such that 
$$
\varphi:=\gamma_X^{-1}(\alpha_X(\beta_X(\id_X))).
$$
Let $i:\ker(\varphi)\to X$ be the canonical inclusion. For every object $T$ in $\cc$, we have a commutative diagram with exact rows
$$
\begin{tikzcd}[column sep=large]
0 \ar[r] & \Hom_{\cc}(T,\ker(\varphi)) \ar[r,"{\Hom_{\cc}(T,i)}"] \ar[d,"\eta_T"'] & \Hom_{\cc}(T,X) \ar[r,"{\Hom_{\cc}(T,\varphi)}"] \ar[d,"\beta_T"'] & \Hom_{\cc}(T,Y) \ar[d,"\gamma_T"] \\
0 \ar[r] & K(T) \ar[r,"\iota_T"'] & F(T) \ar[r,"\alpha_T"'] & G(T).
\end{tikzcd}
$$
Since $\alpha_T(\beta_T(i\circ u))=\gamma_T(\varphi\circ i\circ u)=0$ for any $u \in \Hom_{\cc}(T,\ker(\varphi))$, by universal property of kernel, there is a unique morphism $\eta_T:\Hom_{\cc}(T,\ker(\varphi)) \to K(T)$ in $\Vec$ such that 
$$
\iota_T \circ \eta_T=\beta_T \circ \Hom_{\cc}(T,i).
$$
For $v\in K(T)$, we have
$$
\varphi\circ\beta_T^{-1}(\iota_T(v))=\gamma_T^{-1}(\alpha_T(\iota_T(v)))=0.
$$
By universal property, we can obtain the inverse of $\eta_T$. It remains to show the naturality of $\eta$. For $h\colon T'\to T$ and $u \in \Hom_{\cc}(T,\ker(\varphi))$, the naturality of $\beta$ and $\iota$ gives
$$
\begin{aligned}
\iota_{T'}(\eta_{T'}(u\circ h))
&=\beta_{T'}(i\circ u\circ h)=F(h)(\beta_T(i\circ u))\\
&=F(h)(\iota_T(\eta_T(u)))=\iota_{T'}(K(h)(\eta_T(u))).
\end{aligned}
$$
Since $\iota_{T'}$ is injective, $\eta_{T'}(u\circ h)=K(h)(\eta_T(u))$. Hence, $K$ is representable.
\end{proof}

Now, we show our main result. 

\begin{proposition}\label{Main result}
Let $\cc$, $\dd$ be right pre-rigid multiring categories. Deligne's tensor product $\cc \boxtimes \dd$ is also a right pre-rigid multiring category.
\end{proposition}

\begin{proof}
By Proposition \ref{Deligne multiring}, it suffices to show that $\cc \boxtimes \dd$ is right pre-rigid. Consider an object $T$ in $\cc \boxtimes \dd$. By Lemma \ref{exact sequence}, there is an exact sequence 
$$
\begin{tikzcd}
(X_0\boxtimes Y_0)^m \ar[r,"f"] & (X_0\boxtimes Y_0)^n \ar[r,"g"] & T \ar[r] & 0
\end{tikzcd}
$$
in $\cc \boxtimes \dd$ where $X_0$ in $\cc$ and $Y_0$ in $\dd$. For the sake of brevity, we denote by $Z_0:=X_0 \boxtimes Y_0$ and $Z_0^*:= X_0^* \boxtimes Y_0^*$. Let $S$ be an object in $\cc \boxtimes \dd$. Tensoring the above exact sequence with $S$ and applying the functor $\Hom_{\cc \boxtimes \dd}(-,1_{\cc \boxtimes \dd})$, we obtain the following exact sequence
$$
 0 \to \Hom_{\cc \boxtimes \dd}(S \otimes T,1_{\cc \boxtimes \dd})  \to \Hom_{\cc \boxtimes \dd}(S \otimes  (Z_0)^n,1_{\cc \boxtimes \dd}) \to \Hom_{\cc \boxtimes \dd}(S \otimes (Z_0)^m,1_{\cc \boxtimes \dd}).
$$
This means that 
$$
\ker(\Hom_{\cc \boxtimes \dd}(S \otimes f, 1_{\cc \boxtimes \dd})) \cong \Hom_{\cc \boxtimes \dd}(S \otimes T,1_{\cc \boxtimes \dd}).
$$ 
Furthermore, for any morphism $h:S' \to S$ in $\cc \boxtimes \dd$, since 
$$
(S\otimes f)(h\otimes Z_0^m) = h\otimes f = (h\otimes Z_0^n)(S'\otimes f),
$$
we obtain a natural transformation 
$$
\alpha:\Hom_{\cc \boxtimes \dd}(- \otimes  (Z_0)^n,1_{\cc \boxtimes \dd}) \to \Hom_{\cc \boxtimes \dd}(- \otimes (Z_0)^m,1_{\cc \boxtimes \dd})
$$
which is given on components by $\alpha_S:=\Hom_{\cc \boxtimes \dd}(S \otimes f, 1_{\cc \boxtimes \dd})$. Then, the above isomorphism reads 
$$
\Hom_{\cc \boxtimes \dd}(S \otimes T,1_{\cc \boxtimes \dd}) \cong \ker(\alpha_S). 
$$
We show that this isomorphism is natural in $S$. Indeed, the isomorphism is obtained by the universal property of kernel and the fact that
$$
\alpha_S \Hom_{\cc \boxtimes \dd}(S\otimes g, 1_{\cc \boxtimes \dd}) = \Hom_{\cc \boxtimes \dd}(S\otimes gf, 1_{\cc \boxtimes \dd}) = 0.
$$
We denote this isomorphism by $\phi_S:\Hom_{\cc \boxtimes \dd}(S \otimes T,1_{\cc \boxtimes \dd}) \to \ker(\alpha_S)$. The universal property of kernel tells that 
$$
\mathrm{ker}(\alpha_S) \phi_S = \Hom_{\cc \boxtimes \dd}(S\otimes g, 1_{\cc \boxtimes \dd})
$$ 
where $\mathrm{ker}(\alpha_S): \ker(\alpha_S) \to \Hom_{\cc \boxtimes \dd}(S\otimes (Z_0)^n, 1_{\cc \boxtimes \dd})$ is the canonical inclusion. For any $u$ in $\Hom_{\cc \boxtimes \dd}(S \otimes T,1_{\cc \boxtimes \dd})$ and $h:S' \to S$, we have 
$$
\begin{aligned}
\mathrm{ker}(\alpha_{S'}) \phi_{S'}(u(h\otimes T)) &= \Hom_{\cc \boxtimes \dd}(S'\otimes g, 1_{\cc \boxtimes \dd})(u(h\otimes T))\\
&= u(h\otimes g) = u(S\otimes g) (h \otimes Z_0^n) = \mathrm{ker}(\alpha_S) (\phi_S(u)) (h \otimes Z_0^n)\\
&= \mathrm{ker}(\alpha_{S'}) (\phi_S(u) (h \otimes Z_0^n)).
\end{aligned}
$$
This means that $\phi_{S'}(u(h\otimes T)) = \phi_S(u) (h \otimes Z_0^n)$ i.e. $\phi$ is natural in $S$.

Moreover, denote the canonical projections by $q_i^m:Z_0^m \to Z_0$, $q_i^n:Z_0^n \to Z_0$, $p_i^m:(Z_0^*)^m \to Z_0^*$ and $p_i^n:(Z_0^*)^n \to Z_0^*$. Define
$$
\beta_S: \Hom_{\cc \boxtimes \dd}(S,(Z_0^*)^n) \to \Hom_{\cc \boxtimes \dd}(S\otimes Z_0^n, 1_{\cc \boxtimes \dd}) \ \text{ by } \ \beta_S(u):= \sum_{i=1}^n \ev_{Z_0}((p_i^n u)\otimes q_i^n),
$$
and
$$
\gamma_S: \Hom_{\cc \boxtimes \dd}(S,(Z_0^*)^m) \to \Hom_{\cc \boxtimes \dd}(S\otimes Z_0^m, 1_{\cc \boxtimes \dd}) \ \text{ by } \ \gamma_S(u):= \sum_{i=1}^m \ev_{Z_0}((p_i^m u)\otimes q_i^m).
$$
It is easy to see that $\beta$ and $\gamma$ are natural transformations. We show that $\beta_S$ is an isomorphism. By Lemma \ref{pre-dual of X Y}, we know that $Z_0^*$ is a pre-dual of $Z_0$ i.e. there is an isomorphism 
$$
\Phi_S: \Hom_{\cc \boxtimes \dd}(S,Z_0^*) \to \Hom_{\cc \boxtimes \dd}(S\otimes Z_0, 1_{\cc \boxtimes \dd}) \ \text{ with } \ \Phi_S(u):= \ev_{Z_0}(u\otimes Z_0).
$$
Denote the inverse of $\Phi_S$ by $\Psi_S$. Then, we claim that the inverse of $\beta_S$ is given by 
$$
\begin{aligned}
\theta_S: \Hom_{\cc \boxtimes \dd}(S\otimes Z_0^n, 1_{\cc \boxtimes \dd}) &\to \Hom_{\cc \boxtimes \dd}(S,(Z_0^*)^n)\\
f &\to (\Psi_S(f(S\otimes i_j)))_{j=1,\cdots, n},
\end{aligned}
$$
where $i_j:Z_0 \to Z_0^n$ is the canonical inclusion. Indeed, for any $f$ in $\Hom_{\cc \boxtimes \dd}(S\otimes Z_0^n, 1_{\cc \boxtimes \dd})$, we have 
$$
\begin{aligned}
\beta_S \theta_S(f) (S\otimes i_j) &= \sum_{i=1}^n \ev_{Z_0}((p_i^n \theta_S(f))\otimes q_i^n)(S\otimes i_j)\\
&= \ev_{Z_0}((p_j^n \theta_S(f))\otimes Z_0) = \ev_{Z_0}(\Psi_S(f(S\otimes i_j))\otimes Z_0) = f(S\otimes i_j),
\end{aligned}
$$
and for any $u$ in $\Hom_{\cc \boxtimes \dd}(S,(Z_0^*)^n)$, we have 
$$
\begin{aligned}
p_j^n \theta_S \beta_S (u) &= \Psi_S(\beta_S (u) (S\otimes i_j)) = \Psi_S(\sum_{i=1}^n \ev_{Z_0}((p_i^n u)\otimes q_i^n) (S\otimes i_j))\\
&= \Psi_S(\ev_{Z_0}((p_j^n u)\otimes Z_0)) = p_j^n u.
\end{aligned}
$$
Consequently, we obtain that $\beta_S \theta_S = \id$ and $\theta_S \beta_S = \id$. Replacing $n$ by $m$, one can obtain that $\gamma_S$ is also an isomorphism. Therefore, both $\Hom_{\cc \boxtimes \dd}(- \otimes  (Z_0)^n,1_{\cc \boxtimes \dd})$ and $\Hom_{\cc \boxtimes \dd}(- \otimes  (Z_0)^m,1_{\cc \boxtimes \dd})$ are representable. By Lemma \ref{representable functor}, $\ker(\alpha)$ is representable, and more precisely,
$$
\ker(\alpha_S) \cong \Hom_{\cc \boxtimes \dd}(S,\ker(\varphi)),
$$
where 
$$
\varphi:= \gamma^{-1}_{(Z_0^*)^n} \alpha_{(Z_0^*)^n} \beta_{(Z_0^*)^n}(\id_{(Z_0^*)^n}).
$$
Thus, we obtain the following sequence of isomorphisms
$$
\Hom_{\cc \boxtimes \dd}(S \otimes T,1_{\cc \boxtimes \dd}) \cong \ker(\alpha_S) \cong \Hom_{\cc \boxtimes \dd}(S,\ker(\varphi)), 
$$
which is natural in $S$. Define $T^*:= \ker(\varphi)$. Hence, we obtain a natural isomorphism
$$
\eta: \Hom_{\cc \boxtimes \dd}(-,T^*) \to \Hom_{\cc \boxtimes \dd}(- \otimes T,1_{\cc \boxtimes \dd}) .
$$
Define $\ev_T:= \eta_{T^*}(\id_{T^*})$. Then, for any $u$ in $\Hom_{\cc \boxtimes \dd}(S,T^*)$, we have 
$$
\eta_S(u) = \eta_{T^*}(\id_{T^*})(u\otimes T) = \ev_T(u\otimes T).
$$
As a result, $T^*$ is a pre-dual of $T$ and hence $\cc \boxtimes \dd$ is a right pre-rigid multiring category.
\end{proof}

\begin{example}
Let $H:= \Bbbk[t]$ be the polynomial algebra. It is a bialgebra with coalgebra given by $\Delta(t) = t \otimes t$ and $\varepsilon(t)=1$. Note that $H$ is not a Hopf algebra with this coalgebra structure. It is well known that the category $H\text{-}\mathrm{comod}$ of finite dimensional right $H$-comodules is monoidally equivalent to the category $\Vec_{\N}$ of finite dimensional $\N$-graded $\Bbbk$-vector spaces, see e.g. \cite[Example 1.6.7]{M93}. By \cite[Example 4.2.4]{EGNO15}, $\Vec_{\N}$ is a multiring category with tensor product
$$
(V \otimes W)_n = \bigoplus_{i+j=n} V_i \otimes W_j, 
$$
where $V$ and $W$ are objects in $\Vec_{\N}$. For $V$, $W$ in $\Vec_{\N}$ and $n$ in $\N$, define
$$
[V,W]_n:= \prod_{m\geq 0} \Hom_{\Vec}(V_m,W_{n+m}).
$$
Since $V$ and $W$ are in $\Vec_{\N}$, there are only finitely many $m$ such that $V_m$ and $W_{n+m}$ are non-zero. Hence, $[V,W]_n$ is finite dimensional. This means that $[V,W]$ is an object in $\Vec_{\N}$. Thus, by \cite[Example 2.16]{AGM23}, $\Vec_{\N}$ is right closed.  By \cite[Proposition 2.5]{AGM23}, the category $\Vec_{\N}$ is right pre-rigid.

One can also observe that $\Vec_{\N}$ is not rigid. In fact, we consider $V$ with $V_1=\Bbbk$ and $V_n = 0$ for any $n \not= 1$. Suppose $V$ has a right dual $V^*$. There are morphisms $\ev_{V}:V^* \otimes V \to 1$ and $\coev_V:1 \to V \otimes V^*$ such that $(\id_V \otimes \ev_{V})(\coev_V \otimes \id_V) = \id_V$. Since $1_0 = \Bbbk$ and $1_n = 0$ for $n \not= 0$, we obtain that $\ev_V = 0$ and hence $\id_V=0$. This is a contradiction. As a conclusion, we obtain that $H\text{-}\mathrm{comod}$ is right pre-rigid but not rigid. By Proposition \ref{Main result}, we have $H\text{-}\mathrm{comod} \boxtimes H\text{-}\mathrm{comod} = (H\otimes H)\text{-}\mathrm{comod}$ is a right pre-rigid multiring category.
\end{example}

\section{Pre-rigidity from the opposite direction}\label{opposite direction}

In this section, we prove that if the Deligne's product is right pre-rigid, then both component categories are right pre-rigid, see Proposition \ref{reverse pre-rigid}. As an application, if the Deligne's product has right duals, then both component categories have right duals, see Proposition \ref{reverse rigid}.

\begin{lemma}\label{an isomorphism}
Let $\cc$, $\dd$ be non-zero multiring categories. Let $Y$ be an object in $\dd$ and $Z$ be an object in $\cc \boxtimes \dd$. Then, there is an object $U$ in $\cc$ with isomorphisms
$$
\Hom_{\cc \boxtimes \dd}(T \boxtimes Y,Z) \cong \Hom_{\cc}(T,U)
$$
natural in $T \in \cc$.
\end{lemma}

\begin{proof}
By Remark \ref{opposite exact sequence}, there is an exact sequence
$$
\begin{tikzcd}
0 \ar[r] &  Z \ar[r] & (X'\boxtimes Y')^n \ar[r,"s"] & (X'\boxtimes Y')^m
\end{tikzcd}
$$
in $\cc \boxtimes \dd$, where $X'$ in $\cc$ and $Y'$ in $\dd$. Since $\Hom_{\cc \boxtimes \dd}(T \boxtimes Y, - )$ is left exact, we obtain an exact sequence
$$
0 \to \Hom_{\cc \boxtimes \dd}(T \boxtimes Y,Z) \to \Hom_{\cc \boxtimes \dd}(T \boxtimes Y,(X'\boxtimes Y')^n) \to \Hom_{\cc \boxtimes \dd}(T \boxtimes Y,(X'\boxtimes Y')^m).
$$
By Proposition \ref{Proposition 1.11.2}, for any $k \geq 0$, we have 
$$
\begin{aligned}
\Hom_{\cc \boxtimes \dd}(T \boxtimes Y,(X'\boxtimes Y')^k) &\cong \Hom_{\cc \boxtimes \dd}(T \boxtimes Y,(X'\boxtimes Y'))^k\\
&\cong (\Hom_{\cc}(T,X') \otimes \Hom_{\dd}(Y,Y'))^k\\
&\cong \Hom_{\cc}(T,X')^{dk} \cong \Hom_{\cc}(T,X'^{dk})
\end{aligned}
$$
where $d$ is the dimension of $\Hom_{\dd}(Y,Y')$. It is clear that the sequence of isomorphisms is natural in $T$. This means that $\Hom_{\cc \boxtimes \dd}(- \boxtimes Y,(X'\boxtimes Y')^k)$ is representable. By Lemma \ref{representable functor}, $\Hom_{\cc \boxtimes \dd}(- \boxtimes Y,Z)$ is representable. 
\end{proof}

\begin{proposition}\label{reverse pre-rigid}
Let $\cc$, $\dd$ be non-zero multiring categories. Then, the Deligne's tensor product $\cc \boxtimes \dd$ is right pre-rigid if and only if both $\cc$ and $\dd$ are right pre-rigid.
\end{proposition}

\begin{proof}
$(\Leftarrow)$ It is Proposition \ref{Main result}.   

$(\Rightarrow)$ We show that $\cc$ is right pre-rigid. The argument for $\dd$ is similar. Let $X$ be an object in $\cc$. By Lemma \ref{an isomorphism}, there is an object $U$ in $\cc$ with isomorphisms
$$
\Hom_{\cc \boxtimes \dd}(T \boxtimes 1_{\dd}, (X\boxtimes 1_{\dd})^*) \cong \Hom_{\cc}(T,U)
$$
natural in $T \in \cc$. By Proposition \ref{Proposition 1.11.2}, we have
$$
\begin{aligned}
\Hom_{\cc}(T\otimes X,1_{\cc}) \otimes \Hom_{\dd}(1_{\dd},1_{\dd}) &\cong \Hom_{\cc\boxtimes \dd}((T\otimes X) \boxtimes 1_{\dd}, 1_{\cc\boxtimes \dd})\\
&= \Hom_{\cc\boxtimes \dd}((T \boxtimes 1_{\dd})\otimes (X\boxtimes 1_{\dd}), 1_{\cc\boxtimes \dd})\\
&\cong \Hom_{\cc\boxtimes \dd}(T \boxtimes 1_{\dd}, (X\boxtimes 1_{\dd})^*)\\
&\cong \Hom_{\cc}(T , U).\\
\end{aligned}
$$
It is clear that this isomorphism is natural in $T$. We denote this natural isomorphism by 
$$
\alpha_T: \Hom_{\cc}(T\otimes X,1_{\cc}) \otimes \Hom_{\dd}(1_{\dd},1_{\dd}) \to \Hom_{\cc}(T , U).
$$
Since $\dd$ is non-zero, we are able to choose a $\Bbbk$-linear map $\lambda:\Hom_{\dd}(1_{\dd},1_{\dd}) \to \Bbbk$ such that $\lambda(\id_{1_{\dd}})=1$. Define 
$$
i_T:\Hom_{\cc}(T\otimes X,1_{\cc}) \to \Hom_{\cc}(T , U) \ \text{ by }\  i_T(g):= \alpha_T(g\otimes \id_{1_\dd}),
$$
and 
$$
p_T:\Hom_{\cc}(T , U) \to \Hom_{\cc}(T\otimes X,1_{\cc}) \ \text{ by }\ p_T(h):=(\id \otimes \lambda)\alpha_T^{-1}(h).
$$
Since $\alpha_T$ is natural in $T$, so are $i_T$ and $p_T$. Define $e_T:=i_T p_T:\Hom_{\cc}(T , U) \to \Hom_{\cc}(T , U)$. This gives rise to a natural transformation $e:\Hom_{\cc}(- , U) \to \Hom_{\cc}(- , U)$. It is clear that $p_T i_T =\id$. This means that $i_T$ is injective and $p_T$ is surjective. Therefore,
$$
\im(e_T) = \im(i_T p_T) = \im(i_T).
$$
Since $e_T^2 = e_T$, we have $\im(i_T) = \im(e_T) = \ker(\id-e_T)$. Consequently, we have an exact sequence of functors
$$
\begin{tikzcd}
0 \ar[r] & \Hom_{\cc}(-\otimes X,1_{\cc}) \ar[r,"i"] & \Hom_{\cc}(- , U) \ar[r,"\id-e"] & \Hom_{\cc}(- , U).
\end{tikzcd}
$$
By Lemma \ref{representable functor}, $\Hom_{\cc}(-\otimes X,1_{\cc})$ is representable i.e. there is an object $X^*$ such that 
$$
\beta_T:\Hom_{\cc}(T\otimes X,1_{\cc}) \to \Hom_{\cc}(T,X^*)
$$
is a natural isomorphism. Define
$$
\ev_X:= \beta_{X^*}^{-1}(\id_{X^*}) \in \Hom_{\cc}(X^*\otimes X,1_{\cc}).
$$
Then, for any $f$ in $\Hom_{\cc}(T,X^*)$, we have 
$$
\beta_T^{-1}(f) = \beta_{X^*}^{-1}(\id_{X^*}) (f \otimes \id_X) = \ev_X (f \otimes \id_X).
$$
This means that $X^*$ is a pre-dual of $X$. 
\end{proof}

Next step, we use Proposition \ref{reverse pre-rigid} to obtain the rigid version of Proposition \ref{reverse pre-rigid}, i.e. Proposition \ref{reverse rigid}. To do this, we introduce the following lemma.

\begin{lemma}\label{coev equation}
Let $\cc$ be a monoidal category, and $X$ be an object in $\cc$ which has a right pre-dual $X^*$. Suppose a morphism $c:1 \to X \otimes X^*$ satisfies that 
$$
(\id_X \otimes \ev_{X})(c \otimes \id_X) = \id_X. 
$$
Then, we have
$$
(\ev_{X} \otimes \id_{X^*})(\id_{X^*} \otimes c) = \id_{X^*}.
$$
In particular, $X^*$ is a right dual of $X$.
\end{lemma}

\begin{proof}
Let $T$ be an object in $\cc$. Denote by 
$$
\alpha_T: \Hom_{\cc} ( T,X^* ) \rightarrow \Hom_{\cc}( T\otimes X,1 ) :u\mapsto \ev_{X}\circ ( u\otimes X)
$$
the pre-dual bijection. Define 
$$
\beta_T: \Hom_{\cc}( T\otimes X,1 ) \rightarrow \Hom_{\cc} ( T,X^* ) :f\mapsto (f \otimes \id_{X^*})(\id_T \otimes c).
$$
For any $f$ in $\Hom_{\cc}( T\otimes X,1 )$, we have
$$
\begin{aligned}
\alpha_T (\beta_T(f)) &= \ev_{X} (f \otimes \id_{X^*} \otimes X)(\id_T \otimes c \otimes X)\\
&= f (\id_T \otimes (\id_X \otimes \ev_{X})( c \otimes X)) =f.
\end{aligned}
$$
This means that $\alpha_T \beta_T = \id$. Since $\alpha_T$ is bijective, we obtain that $\beta_T$ is the inverse of $\alpha_T$ for any $T$ in $\cc$. Thus, 
$$
\id_{X^*} = \beta_{X^*}(\alpha_{X^*} (\id_{X^*}) ) = (\ev_{X}  \otimes \id_{X^*})(\id_{X^*} \otimes c).
$$
\end{proof}

\begin{proposition}\label{reverse rigid}
Let $\cc$, $\dd$ be non-zero multiring categories. Then, the Deligne's tensor product $\cc \boxtimes \dd$ has right duals if and only if both $\cc$ and $\dd$ have right duals.
\end{proposition}

\begin{proof}
$(\Leftarrow)$ It is Proposition \ref{Deligne multiring}.

$(\Rightarrow)$ We show that $\cc$ has right duals. The argument for $\dd$ is similar. By Proposition \ref{reverse pre-rigid}, we know that $\cc$ is right pre-rigid. Let $X$ be an object in $\cc$. Denote their right pre-duals by $X^*$. Note that $1_{\dd}^*= 1_{\dd}$. By Lemma \ref{pre-dual of X Y}, $X^* \boxtimes 1_{\dd}$ is a pre-dual of $X \boxtimes 1_{\dd}$ in $\cc \boxtimes \dd$ with evaluation $\ev_{X \boxtimes 1_{\dd}}$. Since $\cc \boxtimes \dd$ is right rigid, $X \boxtimes 1_{\dd}$ has a right dual. By \cite[Remark 2.2]{AGM23}, the right pre-duals are unique up to isomorphism. It follows that $X^* \boxtimes 1_{\dd}$ is a dual of $X \boxtimes 1_{\dd}$ in $\cc \boxtimes \dd$ which turns out to have a coevaluation
$$
\coev_{X \boxtimes 1_{\dd}}: 1_{\cc \boxtimes \dd} \to (X \boxtimes 1_{\dd}) \otimes (X^* \boxtimes 1_{\dd}).
$$
In particular, we have the equation 
$$
(\id_{X \boxtimes 1_{\dd}} \otimes \ev_{X \boxtimes 1_{\dd}})(\coev_{X \boxtimes 1_{\dd}} \otimes \id_{X \boxtimes 1_{\dd}}) = \id_{X\boxtimes 1_{\dd}}.
$$
Furthermore, by Proposition \ref{Proposition 1.11.2} (2), we can write 
$$
\coev_{X \boxtimes 1_{\dd}} = \sum_{s=1}^n f_s \boxtimes g_s,
$$
where $f_s:1_{\cc} \to X \otimes X^*$ and $g_s:1_{\dd} \to 1_{\dd}\otimes 1_{\dd}$ for $s=1, \cdots , n$. We compute 
$$
\begin{aligned}
\id_{X\boxtimes 1_{\dd}} &= (\id_{X \boxtimes 1_{\dd}} \otimes \ev_{X \boxtimes 1_{\dd}})(\coev_{X \boxtimes 1_{\dd}} \otimes \id_{X \boxtimes 1_{\dd}})\\
&= ((\id_X \boxtimes \id_{1_{\dd}}) \otimes (\ev_X \boxtimes \ev_{1_{\dd}}))(\sum_{s=1}^n (f_s \boxtimes g_s) \otimes \id_{X \boxtimes 1_{\dd}})\\
&= ((\id_X \otimes \ev_X) \boxtimes (\id_{1_{\dd}} \otimes \ev_{1_{\dd}}))(\sum_{s=1}^n (f_s \otimes \id_X) \boxtimes (g_s \otimes \id_{1_{\dd}})) \\
&= \sum_{s=1}^n (\id_X \otimes \ev_X)(f_s \otimes \id_X) \boxtimes (\id_{1_{\dd}} \otimes \ev_{1_{\dd}}) (g_s \otimes \id_{1_{\dd}}). 
\end{aligned}
$$
Denote by $a_s:=(\id_X \otimes \ev_X)(f_s \otimes \id_X)$ and $b_s:=(\id_{1_{\dd}} \otimes \ev_{1_{\dd}}) (g_s \otimes \id_{1_{\dd}})$. The above equation amounts to saying that 
$$
\id_{X\boxtimes 1_{\dd}} = \sum_{s=1}^n a_s \boxtimes b_s.
$$
By Proposition \ref{Proposition 1.11.2} (2), we have 
$$
\Hom_{\cc}(X,X) \otimes \Hom_{\dd}(1_{\dd},1_{\dd}) \cong \Hom_{\cc \boxtimes \dd}(X \boxtimes 1_{\dd}, X \boxtimes 1_{\dd}).
$$
Hence, the above equation in $\Hom_{\cc \boxtimes \dd}(X \boxtimes 1_{\dd}, X \boxtimes 1_{\dd})$ can be translated to 
$$
\id_{X}\otimes \id_{1_{\dd}} = \sum_{s=1}^n a_s \otimes b_s
$$
in $\Hom_{\cc}(X,X) \otimes \Hom_{\dd}(1_{\dd},1_{\dd})$. Since $1_{\dd}$ is non-zero, we can choose a $\Bbbk$-linear map $\lambda:\Hom_{\dd}(1_{\dd},1_{\dd}) \to \Bbbk$ such that $\lambda(\id_{1_{\dd}})=1$. Applying $\id_{\Hom_{\cc}(X,X)} \otimes \lambda$ to the above equation, we obtain that 
$$
\id_{X} = \sum_{s=1}^n a_s \lambda(b_s).
$$
Define
$$
c:= \sum_{s=1}^n \lambda(b_s) f_s: 1_{\cc} \to X \otimes X^*.
$$
Therefore,
$$
\begin{aligned}
(\id_X \otimes \ev_X)(c \otimes \id_X) &= (\id_X \otimes \ev_X)(\sum_{s=1}^n \lambda(b_s) f_s \otimes \id_X)\\
&= \sum_{s=1}^n \lambda(b_s)(\id_X \otimes \ev_X)( f_s \otimes \id_X)\\
&= \sum_{s=1}^n \lambda(b_s)a_s = \id_X.
\end{aligned}
$$
By Lemma \ref{coev equation}, $X^*$ is a right dual of $X$. 
\end{proof}

\noindent\textbf{Acknowledgements.} The author would like to thank A. Ardizzoni for meaningful suggestions and comments, and sincerely acknowledge the support provided by CSC (China Scholarship Council) through a PhD student fellowship (No. 202406190047). This paper was written while the author was member of the ``National Group for Algebraic and Geometric Structures and their Applications'' (GNSAGA-INdAM). 

\noindent\textbf{Use of AI.}
The author thanks DeepSeek (v4.1 flash) and ChatGPT (6.3 Astra and earlier versions) for useful discussions in drafting and revising proofs. The author has carefully reviewed and evaluated all AI-assisted content, and takes full responsibility for the content of the paper.


\begin{thebibliography}{}

\bibitem{AGM23}
Ardizzoni A., Goyvaerts I., Menini C.,
\emph{Pre-rigid monoidal categories.}
Quaest. Math. 46 (2023), no. 8, 1503–1546.

\bibitem{BW03} Brzezinski T., Wisbauer R., \emph{Corings and comodules}. London Mathematical Society Lecture Note Series, \textbf{309}. Cambridge University Press, Cambridge, 2003.

\bibitem{D90}
Deligne P., \emph{Catégories tannakiennes}. The Grothendieck Festschrift, Vol. II, 111–195. Progr. Math., 87 Birkhäuser Boston, Inc., Boston, MA, 1990

\bibitem{DP80} Dold A., Puppe D., \emph{Duality, trace, and transfer}. Proceedings of the International Conference on Geometric Topology (Warsaw, 1978), pp. 81–102, PWN,
Warsaw, 1980.

\bibitem{EGNO15} 
Etingof P., Gelaki S., Nikshych D., Ostrik V., \emph{Tensor categories.} Math. Surveys Monogr., 205
American Mathematical Society, Providence, RI, 2015, xvi+343 pp.


\bibitem{GV14}
Goyvaerts I., Vercruysse J.,
\emph{On the duality of generalized Lie and Hopf algebras.}
Adv. Math. 258 (2014), 154–190.

\bibitem{Milne26}
Milne J.~S.,
\emph{Tannakian Categories.}
Book manuscript, almost final version, November 7, 2026.
\url{https://jmilne.org/math/Books/tcbook.pdf}.

\bibitem{M93}
Montgomery S.,
\emph{Hopf algebras and their actions on rings.}
CBMS Regional Conf. Ser. in Math., 82
Published for the Conference Board of the Mathematical Sciences, Washington, DC; by the American Mathematical Society, Providence, RI, 1993, xiv+238 pp.


\end{thebibliography}
\end{document}